\documentclass[11pt]{article}
\usepackage{tikz}
\usetikzlibrary{shapes.geometric,calc,backgrounds}
\usepackage[utf8]{inputenc}
\usepackage[T1]{fontenc}
\usepackage{amsmath,amssymb,amsthm,bm,mathptmx}
\usepackage{indentfirst,microtype,needspace}
\usepackage[left=30mm,right=30mm,top=25mm,bottom=27mm]{geometry}
\usepackage{xcolor,tikz,subcaption,float}
\usetikzlibrary{calc,backgrounds}
\usepackage[colorlinks=true,linkcolor=blue,citecolor=blue,urlcolor=blue]{hyperref}

\newtheorem{theorem}{Theorem}[section]
\newtheorem{lemma}{Lemma}[section]

\newtheorem{problem}{Problem}[section]
\newtheorem{corollary}{Corollary}[section]
\theoremstyle{definition}
\newtheorem{definition}{Definition}[section]
\newtheorem{remark}{Remark}[section]

\begin{document}

\title{Edge-spectral bounds for color-critical graphs under chromatic constraints\thanks{Supported by the National
		Natural Science Foundation of China (No. 12471331).}}

\author{{\bf Benju Wang$^{a,b}$},
{\bf Jinlong Shu$^{c}$}\thanks{Corresponding author. E-mail address: jlshu@shnu.edu.cn (J. Shu)
}
\\
\small $^{a}$ School of Mathematics and Science, Shanghai Normal University, Shanghai 200234, China\\
\small $^{b}$ School of Mathematics and Finance, Chuzhou University, Chuzhou, Anhui 239012, China\\
\small $^{c}$ School of Finance and Business, Shanghai Normal University, Shanghai 200234, China}
\date{}
\maketitle

\begin{abstract}
 Simonovits investigated the Tur\'an problem for
color-critical graphs under chromatic constraints. As a natural counterpart, we investigate the following edge-spectral problem: given a color-critical graph \(H\) with \(\chi(H)=r+1\ge4\) and an integer \(k\ge r+1\), determine a sharp upper bound for the spectral radius \(\rho(G)\) over all \(m\)-edge \(H\)-free graphs \(G\) satisfying \(\chi(G)\ge k\).
Without any constraint on \(\chi(G)\), Nikiforov proved that every \(m\)-edge
	\(K_{r+1}\)-free graph \(G\) satisfies
	\(\rho(G)^2\le 2(1-1/r)m\).
	Recently, Li, Liu and Zhang extended this bound to
	\(m\)-edge \(H\)-free graphs for all sufficiently large \(m\),
	with equality if and only if \(G\) is a regular complete
	\(r\)-partite graph up to isolated vertices.
	The additional constraint \(\chi(G)\ge k\) therefore
	rules out equality.
	
	In this paper, we first prove that every \(m\)-edge \(H\)-free graph \(G\)
	satisfying \(\rho(G)^2\ge 2(1-1/r)m-O(1)\) differs from
	a complete \(r\)-partite graph by only \(O(1)\) edges.
	Using this structural result, we establish a sharp upper
	bound on \(\rho(G)\) under the constraint \(\chi(G)\ge k\)
	for all sufficiently large \(m\).
	We characterize all graphs attaining equality and show
	that each has chromatic number exactly \(k\).
	In particular, when \(k=r+1\), we obtain sharp
	bounds for cliques, generalized books and even wheels.
	In each case, we determine the unique extremal graph up to
	isolated vertices for infinitely many values of \(m\),
	answering the corresponding questions of Lou, Lu and Zhai
	and of Yu, Zhang and Zhang for these edge counts. The bounds for
	generalized books and even wheels refine the unrestricted bounds
	conjectured by Li, Liu and Feng and by Yu, Li and Peng, respectively,
	and extend to certain \(k>r+1\). The proof combines the dense-core method
	 of Fang, Lin and Zhai, the edge-spectral stability theorem of Li, Liu and Zhang, and additional structural arguments.
\end{abstract}

\noindent\textit{Keywords:} Spectral radius; Color-critical graph; Extremal graph.\\
\noindent\textit{AMS Classification:} 05C35; 05C50

\section{Introduction}

Spectral Tur\'an problems have attracted considerable attention
in recent years. One line of research concerns the spectral
radius of graphs with a given number of edges
(see, e.g.,~\cite{N02,N09C4,ZLS,N21,LLZbooks,LLZ}).
For a graph \(G\), let \(\rho(G)\) denote the spectral radius
of its adjacency matrix \(A(G)\) and \(\chi(G)\) its chromatic
number. A graph is \(H\)-free if it contains no subgraph
isomorphic to \(H\).
We write \(K_r\) and \(C_r\) for the complete graph and
the cycle on \(r\) vertices, respectively.
Throughout this paper we disregard isolated vertices when
characterizing equality cases.

Given a graph \(H\) and a positive integer \(m\),
the Brualdi--Hoffman--Tur\'an problem asks for the maximum
spectral radius among all \(m\)-edge \(H\)-free graphs and
a characterization of the extremal graphs.
A pioneering result in this direction is due to
Nosal~\cite{Nosal}, who proved in 1970 that every triangle-free
graph \(G\) with \(n\) vertices and \(m\) edges satisfies
\(\rho(G)\le\sqrt{m}\).
This is a spectral strengthening of Mantel's theorem, since
\(2m/n\le\rho(G)\le\sqrt{m}\) immediately implies \(m\le n^2/4\).
In 2002, Nikiforov~\cite{N02} used the Motzkin–Straus theorem~\cite{MS} to extend Nosal’s bound to \(K_{r+1}\)-free graphs, yielding the following edge-spectral analogue of Turán’s theorem. The equality cases were later characterized in~\cite{N06,N09}.

\begin{theorem}[Nikiforov~\cite{N02,N06,N09}]
	\label{lem:nik-edge}
	Let \(r\ge2\) be an integer. If \(G\) is an \(m\)-edge
	\(K_{r+1}\)-free graph, then
	\(\rho(G)^2\le 2(1-1/r)m\).
	For \(r=2\), equality holds if and only if \(G\) is complete
	bipartite. For \(r\ge3\), equality holds if and only if \(G\)
	is a regular complete \(r\)-partite graph.
\end{theorem}

Beyond cliques, the Brualdi--Hoffman--Tur\'an problem has
been extensively studied for various classes of graphs,
including cycles~\cite{N09C4,ZLS},
complete bipartite graphs~\cite{ZLS},
books and generalized books~\cite{N21,LLZbooks},
fans and friendship graphs~\cite{YLP},
and wheels~\cite{FZZ,LLZ}.
For a detailed account of recent developments, we refer
the reader to the survey by Yu, Zhang and Zhang~\cite{YuZhangZhang}.

A more general question naturally arises. To what extent
is the maximum spectral radius of an \(m\)-edge \(H\)-free
graph determined by the chromatic number of \(H\)?
For general \(H\)-free graphs, Li, Liu and Zhang established
the following edge-spectral analogue of the
Erd\H{o}s--Stone--Simonovits theorem, confirming a conjecture
of Li, Liu and Feng~\cite{LLF}.

\begin{theorem}[Li, Liu and Zhang~\cite{Stab}]
	\label{lem:edge-ESS}
	Let \(H\) be a fixed graph with \(\chi(H)=r+1\ge3\).
	If \(G\) is an \(m\)-edge \(H\)-free graph, then
	\[
	\rho(G)^2\le 2\Big(1-\frac1r+o(1)\Big)m.
	\]
\end{theorem}


\subsection{Color-critical graphs and the main result}

A graph \(H\) is called \emph{color-critical} if it contains
an edge \(e\) such that \(\chi(H-e)<\chi(H)\).
Such an edge is called a \emph{critical edge}.
Typical examples include complete graphs, odd cycles,
generalized books and even wheels.
Tur\'an graphs show that the bound in
Theorem~\ref{lem:edge-ESS} is asymptotically sharp.
A natural question is whether the error term in
Theorem~\ref{lem:edge-ESS} may be dropped when \(H\)
is color-critical and \(\chi(H)\ge4\).
Yu and Li~\cite{YL} asked which \(m\)-edge
\(H\)-free graphs attain the maximum spectral radius for
a fixed color-critical graph \(H\).
Using their edge-spectral stability theorem~\cite{Stab},
Li, Liu and Zhang subsequently obtained the following result.

\begin{theorem}[Li, Liu and Zhang~{\cite{LLZ}}]
	\label{lem:llz-unrestricted}
	Let \(H\) be a fixed color-critical graph with
	\(\chi(H)=r+1\ge4\).
	If \(G\) is an \(m\)-edge \(H\)-free graph, then
	$
	\rho(G)^2\le 2\big(1-\frac1r\big)m
	$
	for all sufficiently large \(m\), with equality if and
	only if \(G\) is a regular complete \(r\)-partite graph.
\end{theorem}

Since every graph attaining equality in
Theorem~\ref{lem:llz-unrestricted} is \(r\)-partite,
it is natural to consider the corresponding extremal
problem for non-\(r\)-partite graphs or equivalently, for graphs $G$ satisfying \(\chi(G)\ge r+1\).
For graphs of given order, Brouwer~\cite{Brouwer} proved
that every non-\(r\)-partite \(K_{r+1}\)-free
graph on \(n\ge 2r+1\) vertices has at most
\(e(T_{n,r})-\lfloor n/r\rfloor+1\) edges, where
\(T_{n,r}\) denotes the \(r\)-partite Tur\'an graph
on \(n\) vertices.
	For a more general lower bound on \(\chi(G)\), Simonovits’s theorem provides the following special case.

\begin{theorem}[Simonovits~{\cite{Simonovits74}}]
	\label{lem:S-restricted}
	Let \(H\) be a fixed color-critical graph with
	\(\chi(H)=r+1\ge3\), and let \(k\ge r+1\) be a fixed
	integer. Then there exists an integer \(a=a(H,k)\)
	such that
	\[
	\max\{e(G): |V(G)|=n,\ H\nsubseteq G,\ \chi(G)\ge k\}
	=e(T_{n,r})-\frac{an}{r}+O(1).
	\]
\end{theorem}
Li and Peng~\cite{LP} proposed studying the spectral analogue
of this problem for graphs of given order.
Recently, Wang and Shu~\cite{WS} studied
	forbidden cycles under chromatic constraints for graphs of given size.
For cliques, Lou, Lu and Zhai~\cite{LouLuZhai}
raised the question of which non-\(r\)-partite
\(K_{r+1}\)-free graphs with \(m\) edges attain the maximum
spectral radius. Yu, Zhang and Zhang~\cite[Problem~13]{YuZhangZhang} posed
	the corresponding question for color-critical graphs \(H\)
	with \(\chi(H)=r+1\ge4\).
	In this paper, we allow any fixed lower bound \(k\ge r+1\) on \(\chi(G)\),
	as in Simonovits' problem.

\begin{problem}
	Let \(H\) be a fixed color-critical graph with
	\(\chi(H)=r+1\ge4\), and let \(k\ge r+1\) be a fixed integer.
	How large can the spectral radius of an \(m\)-edge
	\(H\)-free graph \(G\) be if \(\chi(G)\ge k\)?
\end{problem}

	For all sufficiently large \(m\), we establish a sharp upper
	bound on \(\rho(G)\) and characterize all graphs attaining equality.
To state our main result, we first introduce the
following construction.

\begin{definition}\label{def:Fs}
	Let \(r\ge 3\) and \(s\ge 1\) be integers, and let \(q,h\) be
	nonnegative integers.
	Let \(V_1,\ldots,V_r\) be the parts of \(K_{s,\ldots,s}\),
	each of order \(s\).
	Let \(F(s)\) be the graph obtained from \(K_{s,\ldots,s}\)
	by deleting \(q\) edges and adjoining new vertices together
	with \(h\) edges.
	Each added edge has at least one new endpoint, and every
	new vertex is incident with an added edge.
\end{definition}

We call the endpoints of deleted or added edges
\emph{marked vertices}.
Let \(\mathcal F=\{F(s)\}_s\) be the graph family obtained
by varying only the number of unmarked vertices in each
part, keeping the marked vertices and all edge modifications
fixed.
Fix a color-critical graph \(H\) with \(\chi(H)=r+1\ge4\)
and an integer \(k\ge r+1\).
We consider all such families \(\mathcal F\) for which
\(F(s)\) is \(H\)-free and \(\chi(F(s))\ge k\) for all
sufficiently large integers \(s\).
Define \(\mathcal F_{H,k}\) as the set of these families
attaining the minimum value of \(q+h\).
By Lemma~\ref{lem:max-construction}, \(\mathcal F_{H,k}\)
is nonempty and finite up to isomorphism.

For $\mathcal F\in\mathcal F_{H,k}$, an equitable partition
of $F(s)$ is obtained by taking each marked vertex as a
singleton class and grouping the unmarked vertices in each
part into one class.
Let $\lambda_F(s)$ denote the spectral radius of the
corresponding quotient matrix.
Thus $\lambda_F(s)=\rho(F(s))$ for all sufficiently large
integers $s$.
The same quotient matrix formula defines $\lambda_F(s)$
for all sufficiently large real $s$.
For a sufficiently large integer \(m\),
let $s_F$ be the positive real solution of
\begin{equation}\label{eq:edgecount}
	\binom{r}{2}s_F^2+h-q=m.
\end{equation}

For fixed \(H\) and \(k\), define
$
\rho_{H,k}(m)
=\max_{\mathcal F\in\mathcal F_{H,k}}\lambda_F(s_F).
$
We obtain the following result.

\begin{theorem}\label{th:main}
	Let $H$ be a fixed color-critical graph with
	$\chi(H)=r+1\ge4$, and let $k\ge r+1$ be a fixed integer.
	If $G$ is an $m$-edge $H$-free graph with $\chi(G)\ge k$,
	where $m$ is sufficiently large, then
	\[
	\rho(G)\le\rho_{H,k}(m).
	\]
	Equality holds if and only if \(G\cong F(s_F)\) for some
	maximizing family \(\mathcal F\in\mathcal F_{H,k}\)
	with \(s_F\in\mathbb N\).
\end{theorem}
The bound is attained for infinitely many values of \(m\).
Since \(k\ge r+1\), every family in \(\mathcal F_{H,k}\)
satisfies \(q+h\ge1\).
	As \(q+h\) is the same for all these families,
	Lemmas~\ref{lem:analytic} and~\ref{lem:max-construction} give
	$
	2\big(1-\frac1r\big)m-\rho_{H,k}(m)^2
	=2\big(1-\frac1r\big)(q+h)+o(1).
$
	Thus the gap between the bounds on \(\rho(G)^2\) in
	Theorems~\ref{lem:llz-unrestricted} and~\ref{th:main}
	tends to a positive constant.
By Lemma~\ref{lem:max-construction}, every graph attaining
equality in Theorem~\ref{th:main} has chromatic number
exactly \(k\). Hence the same sharp bound and equality
cases hold when \(\chi(G)=k\).

The key step in the proof of Theorem~\ref{th:main} is to characterize the structure of \(m\)-edge \(H\)-free graphs \(G\) satisfying \(2(1-1/r)m-\rho(G)^2=O(1)\). In their edge-spectral analogue of the Erdős–Simonovits stability theorem~\cite{Simonovits68}, Li, Liu and Zhang~\cite{Stab} proved that any such graph differs from a Turán graph on some vertex subset by \(o(m)\) edges. We show that only \(O(1)\) edge modifications are needed, provided the part sizes may differ by \(O(1)\).

\begin{theorem}\label{th:structure}
	Let \(H\) be a fixed color-critical graph with
	\(\chi(H)=r+1\ge4\), and let \(c\ge0\) be fixed. For all sufficiently large \(m\), 
	if \(G\) is an \(m\)-edge \(H\)-free graph satisfying
	\[
	\rho(G)^2\ge 2\big(1-\frac1r\big)m-c,
	\]
	then there exists a
	complete \(r\)-partite graph \(K\) on a subset of \(V(G)\)
	such that
	$
	|E(G)\triangle E(K)|=O(1).
	$
	Each part of \(K\) is independent in \(G\) and has size
	\(|V(K)|/r+O(1)\).
\end{theorem}

\subsection{Applications of the main result}

	Yu, Zhang and Zhang~\cite[Problem~14]{YuZhangZhang} asked which
	\(m\)-edge \(H\)-free graphs \(G\) with \(\chi(G)\ge r+1\)
	maximize \(\rho(G)\) when \(H\) is a clique, a generalized book
	or an even wheel. For the latter two classes, we also consider
	\(\chi(G)\ge k\) for certain \(k>r+1\).
The \emph{join} $G_1\vee G_2$ of two vertex-disjoint graphs
$G_1$ and $G_2$ is obtained by adding all edges between
$V(G_1)$ and $V(G_2)$.
In each corollary below, we write \(s\) for
\(s_F\) defined by~\eqref{eq:edgecount}.

	\subsubsection{Cliques and generalized books}

For integers $r\ge2$ and $t\ge1$, the \emph{generalized book}
$B_{r,t}=K_r\vee tK_1$ consists of $t$ copies of $K_{r+1}$
sharing a common $K_r$.
In particular, $B_{r,1}=K_{r+1}$ and $B_{2,t}$ is the
ordinary book with $t$ pages.
For results on non-bipartite graphs, see~\cite{LNW,ZS,LFP}
for triangles and~\cite{LM,ZLL} for ordinary books.

Since every edge of the common \(K_r\) is critical,
\(B_{r,t}\) is color-critical with chromatic number \(r+1\).
For fixed \(r\ge3\) and \(t\ge2\),
Theorem~\ref{lem:llz-unrestricted} therefore gives the same
sharp bound and equality cases for \(B_{r,t}\)-free graphs
as for \(K_{r+1}\)-free graphs.
We shall see that the two classes have different equality
cases under the additional condition \(\chi(G)\ge r+1\).

We now define the two graphs that occur in the
equality cases of the following corollary.

\begin{definition}\label{def:JA}
	Let $r\ge3$ and $s\ge1$ be integers.
	For each $i=1,\ldots,r$, choose a vertex $a_i$
	in the $i$th part of $K_{s,\ldots,s}$.
	
	\begin{enumerate}
		\item[\textup{(i)}]
		$J_{r,s}$ is obtained from $K_{s,\ldots,s}$
		by adding a vertex whose neighborhood is
		$\{a_1,\ldots,a_r\}$.
		
		\item[\textup{(ii)}]
		$A_{r,s}$ is obtained from $J_{r,s}$ by deleting
		the edge $a_1a_2$.
	\end{enumerate}
\end{definition}

Observe that \(J_{r,s}\) contains exactly one copy of
\(K_{r+1}\) and is thus \(B_{r,t}\)-free for all \(t\ge2\).
Let \(\lambda_J(s)\) and \(\lambda_A(s)\)
denote the spectral radii of the corresponding quotient
matrices.
For a color-critical graph $H$ satisfying $\chi(H)=r+1$,
define
\[
X(H)=\{v\in V(H): d_H(v)=r,\ \chi(H-v)=r\}.
\]

The following corollary identifies the maximizing family
in each of the two cases.

\begin{corollary}\label{cor:four}
	Let $H$ be a fixed color-critical graph with
	$\chi(H)=r+1\ge4$.
	Let $G$ be an $m$-edge $H$-free graph with
	$\chi(G)\ge r+1$, where $m$ is sufficiently large.
	Then the following hold.
	
	\begin{enumerate}
		\item[\textup{(i)}]
		If $X(H)=\varnothing$, then
		$\rho(G)\le\lambda_J(s)$, where
		$m=\binom{r}{2}s^2+r$.
		
		\item[\textup{(ii)}]
		If $X(H)\ne\varnothing$ and $K_{r+1}\subseteq H$,
		then $\rho(G)\le\lambda_A(s)$, where
		$m=\binom{r}{2}s^2+r-1$.
	\end{enumerate}
	
	Equality holds if and only if $s$ is
	an integer and $G$ is isomorphic to $J_{r,s}$ or
	$A_{r,s}$, respectively.
\end{corollary}
For \(H=B_{r,t}\) with \(t\ge2\), each vertex of the common
\(K_r\) has degree \(r-1+t>r\), and deleting any vertex outside
this clique leaves a copy of \(K_{r+1}\). Hence \(X(H)=\varnothing\),
so part~\textup{(i)} applies.
For \(H=K_{r+1}\), we have \(X(H)=V(H)\).
Thus part~\textup{(ii)} resolves the problem of Lou, Lu and
Zhai~\cite{LouLuZhai} for \(m=\binom{r}{2}s^2+r-1\) with
\(s\) a sufficiently large integer, by identifying \(A_{r,s}\)
as the unique extremal graph.

\begin{figure}[H]
		\centering
		\definecolor{bookblue}{HTML}{394CE7}
		\definecolor{bookgreen}{HTML}{008553}
		\definecolor{bookred}{HTML}{DD3552}
		\definecolor{bookpurple}{HTML}{A21CA4}
			\scalebox{0.85}{
				\begin{tikzpicture}[
					font=\small,
					line cap=round,
					part/.style={draw=black!82, line width=.84pt},
					original edge/.style={draw=black!80, line width=.63pt},
					added edge/.style={draw=bookgreen, line width=1.04pt},
					vertex/.style={
						circle, draw=black, fill=bookblue,
						line width=.49pt, minimum size=5.75pt, inner sep=0pt},
					new vertex/.style={vertex, fill=bookred, minimum size=6.3pt}]
					
					\foreach \i/\side in {1/-1,2/1}{
						\draw[part] (1.93*\side,1.74) ellipse[x radius=1.52cm,y radius=.79cm];
						\coordinate (a\i) at (1.23*\side,1.36);
						\coordinate (b\i) at (2.06*\side,2.18);
						\coordinate (c\i) at (2.96*\side,1.74);	
						\node at (1.93*\side,2.85) {$V_{\i}$};
					}
					\draw[part] (0,-1.83) ellipse[x radius=1.65cm,y radius=.77cm];
					\coordinate (a3) at (0,-1.56);
					\coordinate (b3) at (-.88,-2.14);
					\coordinate (c3) at (.88,-2.14);
					\node at (0,-2.93) {$V_3$};
					
					\foreach \i/\j in {1/2,1/3,2/3}{
						\foreach \u in {a,b,c}{
							\foreach \v in {a,b,c}{
								\draw[original edge] (\u\i)--(\v\j);
							}
						}
					}
					
					\coordinate (z1) at (-.46,.36);
					\coordinate (z2) at (.46,.36);
					\foreach \i in {1,2,3}{
						\draw[added edge] (z1)--(a\i)--(z2);
					}
					\draw[bookpurple,line width=1.24pt] (z1)--(z2);
					
					\node[new vertex] at (z1) {};
					\node[new vertex] at (z2) {};
					\node at (-.186,.06) {$z_1$};
					\node at (.186,.06) {$z_2$};
					
					\foreach \i in {1,2,3}{
						\foreach \u in {a,b,c}{
							\node[vertex] at (\u\i) {};
						}
					}
					\node at (-.47,1.145) {$a_1$};
					\node at (.47,1.145) {$a_2$};
					\node[below=2pt] at (a3) {$a_3$};
					
					\node[font=\normalsize] at (0,-3.56) { $J_{3,3}^{(2)},\ k=5$};
				\end{tikzpicture}
			}
					
		\caption{The graph \(J_{3,3}^{(2)}\) with added vertices \(z_1\) and \(z_2\).}
		\label{fig:books}
	\end{figure}
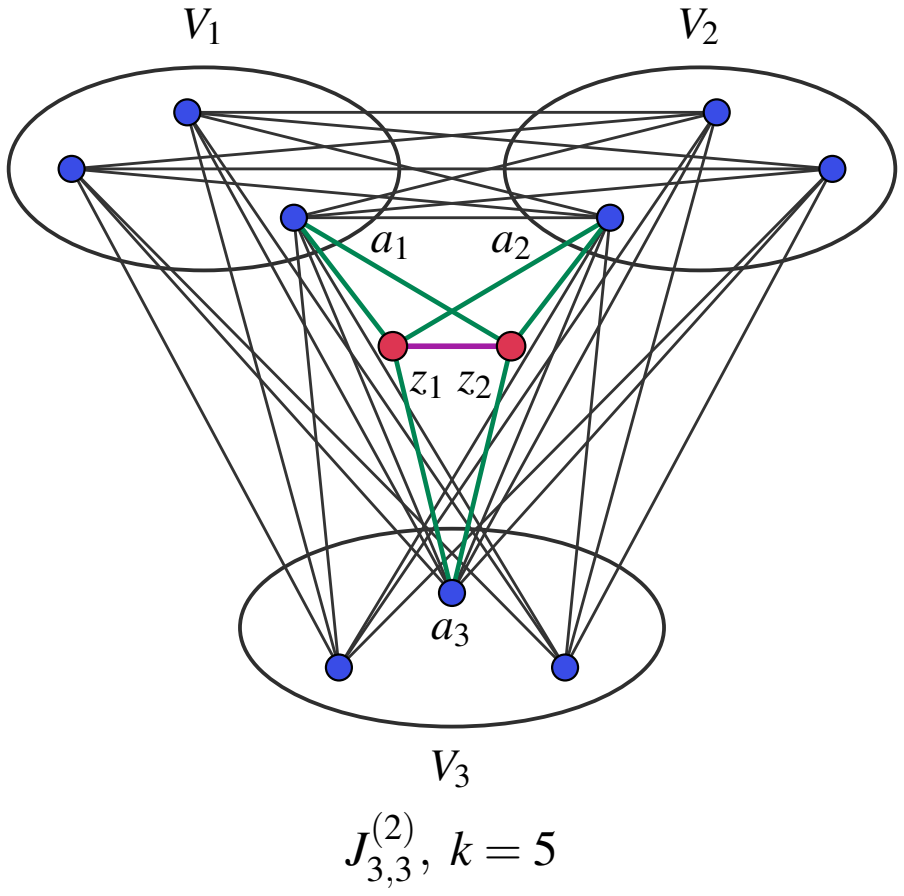

	We now extend the bound for \(B_{r,t}\)-free
	graphs to \(r+1\le k\le r+t-1\).
	To describe the corresponding extremal construction, we introduce the following family of graphs.
	\begin{definition}\label{def:Jell}
		For an integer \(\ell\ge1\), let \(J_{r,s}^{(\ell)}\) be obtained
		from \(K_{s,\ldots,s}\) by adding a clique of order \(\ell\).
		Each vertex of this clique has precisely \(a_1,\ldots,a_r\)
		as its neighbors in \(K_{s,\ldots,s}\).
 See Figure \ref{fig:books} for the case \(r=s=3\) and \(\ell=2\).
	\end{definition}
		In particular, \(J_{r,s}^{(1)} = J_{r,s}\), which corresponds to part (i) of Definition~\ref{def:JA}.
	Let \(\lambda_{J}^{(\ell)}(s)\) denote the spectral
	radius of the corresponding quotient matrix.

	\begin{corollary}\label{cor:generalized-books}
		Let \(r\ge3\), \(t\ge2\) and \(r+1\le k\le r+t-1\)
		be fixed integers, and let \(\ell=k-r\).
		If \(G\) is an \(m\)-edge \(B_{r,t}\)-free graph
		with \(\chi(G)\ge k\), where \(m\) is sufficiently
		large, then
		\[
		\rho(G)\le\lambda_{J}^{(\ell)}(s),
		\]
			where $m=\binom{r}{2}s^2+r\ell+\binom{\ell}{2}$. Equality holds if and only if \(s\) is an integer
		and \(G\cong J_{r,s}^{(\ell)}\).
	\end{corollary}

	\subsubsection{Even wheels}

For an integer \(\ell\ge3\), the \emph{wheel}
\(W_{\ell+1}=K_1\vee C_\ell\) is formed by joining a new
vertex to every vertex of \(C_\ell\).
A wheel is \emph{even} or \emph{odd} according to the
parity of its order.
In particular, the even wheels are
\(W_{2j+2}=K_1\vee C_{2j+1}\) for \(j\ge1\).
Note that \(W_{2j+2}\) is color-critical with chromatic
number four. For each fixed \(j\ge2\) and all sufficiently large \(n\), Yuan, Liu and Zhou~\cite{YLZ}
determined the maximum number of edges in an \(n\)-vertex
non-tripartite \(W_{2j+2}\)-free graph and characterized all
extremal graphs.
	For graphs of sufficiently large size \(m\), Li, Liu and
	Zhang~\cite{LLZ} confirmed a conjecture of Yu, Li and
	Peng~\cite{YLP} by proving that every \(W_{2j+2}\)-free graph
	satisfies \(\rho(G)^2\le 4m/3\), with equality only for regular
	complete tripartite graphs. We consider the case \(\chi(G)\ge4\).

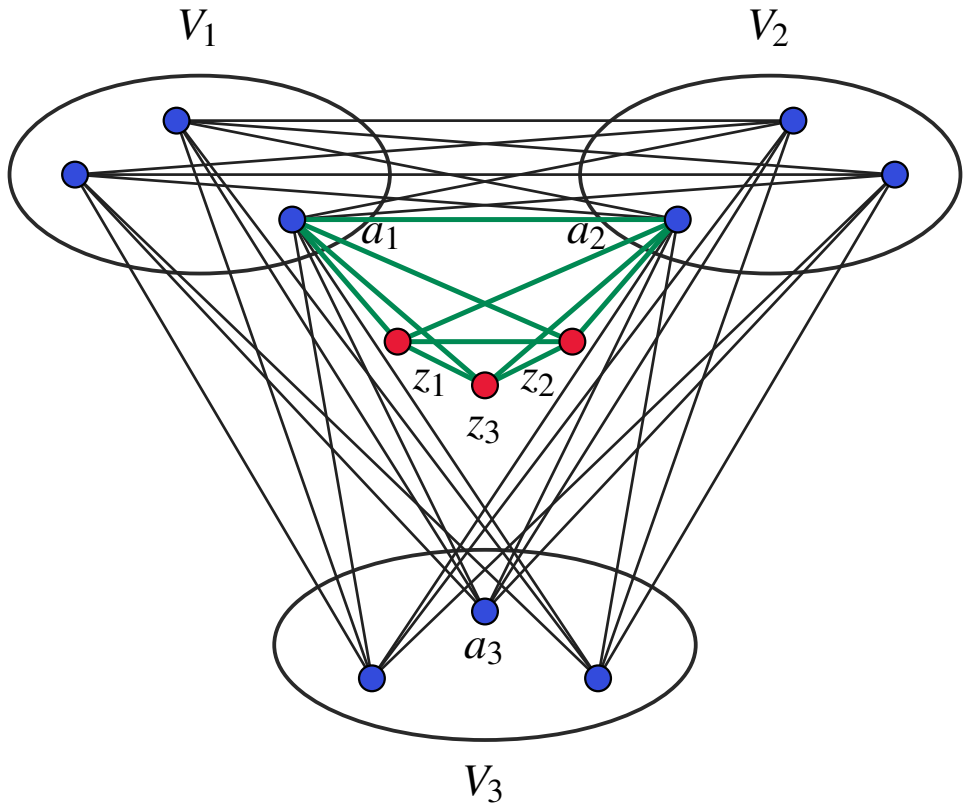
\begin{figure}[H]
		\centering
		\definecolor{wheelblue}{HTML}{334BDC}
		\definecolor{wheelred}{HTML}{E81936}
		\definecolor{wheelgreen}{HTML}{008953}
		\definecolor{wheelpurple}{HTML}{BD0894}
		
		\scalebox{0.85}{%
			\begin{tikzpicture}[
				font=\small, line cap=round,
				part/.style={draw=black!84, line width=.84pt},
				core edge/.style={draw=black!87, line width=.60pt},
				added edge/.style={draw=wheelgreen, line width=1.10pt},
				vertex/.style={
					circle, draw=black, fill=wheelblue,
					line width=.5pt, minimum size=5.7pt, inner sep=0pt
				},
				new vertex/.style={vertex, fill=wheelred}
				]
				
				\foreach \i/\sign in {1/-1,2/1}{
					\draw[part] (2.22*\sign,1.30)
					ellipse[x radius=1.48cm,y radius=.77cm];
					
					\coordinate (a\i) at (1.50*\sign,.95);
					\coordinate (b\i) at (2.40*\sign,1.72);
					\coordinate (c\i) at (3.19*\sign,1.30);
					\node at (2.22*\sign,2.44) {$V_{\i}$};
				}
				
				\draw[part] (0,-2.36)
				ellipse[x radius=1.64cm,y radius=.74cm];
				\coordinate (a3) at (0,-2.10);
				\coordinate (b3) at (-.88,-2.62);
				\coordinate (c3) at ( .88,-2.62);
				\node at (0,-3.44) {$V_3$};
				
				\foreach \i/\j in {1/2,1/3,2/3}{
					\foreach \u in {a,b,c}{
						\foreach \v in {a,b,c}{
							\draw[core edge] (\u\i)--(\v\j);
						}
					}
				}
				
				\coordinate (z1) at (-.68,0);
				\coordinate (z2) at ( .68,0);
				\coordinate (z3) at (0,-.34);
				
				\draw[added edge] (a1)--(a2);
				\foreach \j in {1,2,3}{
					\draw[added edge] (a1)--(z\j)--(a2);
				}
				\draw[added edge] (z1)--(z2)--(z3)--cycle;
				
				\foreach \i in {1,2,3}{
					\foreach \u in {a,b,c}{
						\node[vertex] at (\u\i) {};
					}
					\node[new vertex] at (z\i) {};
				}
				
				\node at (-.80,.82) {$a_1$};
				\node at ( .80,.82) {$a_2$};
				\node[below=2pt] at (a3) {$a_3$};
				
				\node at (-.42,-.32) {$z_1$};
				\node at ( .42,-.32) {$z_2$};
				\node[below=3pt] at (z3) {$z_3$};
				
			\end{tikzpicture}%
		}
		
		\caption{The graph \(L_{5,3}\) with added vertices $z_1, z_2, z_3$.}
		\label{fig:wheels}
	\end{figure}

Let \(H=K_{r-2}\vee C_{2j+1}\) with \(j\ge2\). Every vertex of the cycle lies in \(X(H)\) and \(\omega(H)=r\). Hence neither part of Corollary~\ref{cor:four} applies. For \(r=3\), this graph is the even wheel \(W_{2j+2}\).
\begin{definition}\label{def:D}\label{def:L}
	Let \(s\ge1\) be an integer.
	\begin{enumerate}
		\item[\textup{(i)}]
		For an integer \(r\ge3\), choose one vertex \(a_i\) from each part \(V_i\) of \(K_{s,\ldots,s}\).
		Let \(D_{r,s}\) be obtained from \(K_{s,\ldots,s}\) by deleting edges \(a_1a_2,a_1a_3\) and adding a vertex whose neighborhood is \(\{a_1,\ldots,a_r\}\).

		\item[\textup{(ii)}]
		For integers \(k\ge5\) and \(s\ge1\), let \(L_{k,s}\)
		be the graph obtained by identifying an edge of \(K_k\)
		with an edge of the complete tripartite graph \(K_{s,s,s}\). See Figure \ref{fig:wheels} for the case $k = 5$.
	\end{enumerate}
\end{definition}

	Let \(\lambda_D(s)\) and \(\lambda_L(s)\) denote the spectral
	radii of the corresponding quotient matrices.
	
	\begin{corollary}\label{cor:wheels}
		Let \(r\ge3\), \(j\ge2\) and \(k\ge r+1\) be fixed
		integers, and let \(H=K_{r-2}\vee C_{2j+1}\).
		Let \(G\) be an \(m\)-edge \(H\)-free graph with
		\(\chi(G)\ge k\), where \(m\) is sufficiently large.
		Then the following hold.
		
		\begin{enumerate}
			\item[\textup{(i)}]
			If \(k=r+1\), then
			\(\rho(G)\le\lambda_D(s)\), where
			\(m=\binom{r}{2}s^2+r-2\).
			
			\item[\textup{(ii)}]
			If \(r=3\) and \(5\le k\le2j+1\), then
			\(\rho(G)\le\lambda_L(s)\), where
			\(m=3s^2+\binom{k}{2}-1\).
		\end{enumerate}
		
		Equality holds if and only if \(s\) is
		an integer and \(G\) is isomorphic to \(D_{r,s}\)
		or \(L_{k,s}\), respectively.
	\end{corollary}

	Part~\textup{(i)} treats the more general graph
	\(K_{r-2}\vee C_{2j+1}\), which is the even wheel \(W_{2j+2}\) when \(r=3\). 
	For every sufficiently large integer \(s\), part~\textup{(i)}
	with \(r=3\) resolves the case \(H=W_{2j+2}\), \(j\ge2\),
	of Problem~14 in Yu, Zhang and Zhang~\cite{YuZhangZhang}
	for \(m=3s^2+1\). For \(W_4=K_4\), Corollary~\ref{cor:four}
	\textup{(ii)} gives the corresponding result for \(m=3s^2+2\). Part~\textup{(ii)} extends this even-wheel result to lower chromatic bounds \(5\le k\le 2j+1\). This range is best possible for the construction \(L_{k,s}\), as the \(K_k\) subgraph of \(L_{k,s}\) contains \(W_{2j+2}\) whenever \(k\ge2j+2\).

\medskip
\noindent\textbf{Notation.}
All graphs considered in this paper are finite, simple
and undirected.
For a graph \(G\), let \(V(G)\) and \(E(G)\) denote its
vertex set and edge set, respectively, and set
\(e(G)=|E(G)|\).
For \(v\in V(G)\), let \(N_G(v)\) denote the neighborhood
of \(v\) and \(d_G(v)=|N_G(v)|\) its degree.
For \(S\subseteq V(G)\), let \(G[S]\) denote the subgraph
of \(G\) induced by \(S\).
We write \(G-v\) for the graph obtained by deleting \(v\),
and \(G-e\), \(G+e\) for the graphs obtained by removing
an edge and inserting a non-edge, respectively.
Let \(K_{n_1,\dots,n_r}\) denote the complete \(r\)-partite
graph with parts of sizes \(n_1,\dots,n_r\).
Let \(T_{U,r}\) denote the complete \(r\)-partite graph
on vertex set \(U\) whose part sizes differ by at most one.

\section{Preliminaries}

In this section, we collect several lemmas used in the proof of
Theorem~\ref{th:main}. Throughout, let \(\alpha=1-\frac{1}{r}\), and write
\(d(G,T)=|E(G)\triangle E(T)|\) for the number of edges in exactly
one of \(G\) and \(T\). The following stability theorem of Li, Liu
and Zhang \cite{Stab} shows that an \(H\)-free graph whose spectral radius is
close to \(\sqrt{2\alpha e(G)}\) can be transformed into an
\(r\)-partite Tur\'an graph together with isolated vertices by
adding or deleting a small proportion of its edges.
Throughout, we assume that \(m\) is sufficiently large.

\begin{lemma}[Edge-spectral stability {\cite{Stab}}]\label{lem:stability}
	Let \(F\) be a graph with \(\chi(F)=r+1\ge 4\).
	For every \(\varepsilon>0\), there exist \(\delta>0\) and \(m_0\)
	such that if \(G\) is an \(F\)-free graph with \(m\ge m_0\) edges
	and \(\rho(G)^2\ge (1-\frac{1}{r}-\delta)2m\), then
	there exists a
	Tur\'an graph \(T_{C,r}\) on \(C\subseteq V(G)\) such that
	\(d(G,T_{C,r})\le \varepsilon m\).
\end{lemma}

For $0<\varepsilon<1/5$, define $\Phi(G)=\rho(G)/\sqrt{e(G)}$. Fang, Lin and Zhai~\cite{FLZ} defined an $\varepsilon$-core as a graph $G$ without isolated vertices containing no subgraph $G'$ satisfying both
\begin{equation}\label{core}
0<e(G)-e(G')<\varepsilon e(G),\quad
\Phi(G')-\Phi(G)\ge\frac{\varepsilon\bigl(e(G)-e(G')\bigr)}{2e(G)}.
\end{equation}

The following lemma gives a relation between the Perron coordinates of an $\varepsilon$-core and its vertex degrees.

\begin{lemma}[Fang, Lin and Zhai {\cite[Lemmas~4.3 and~4.4]{FLZ}}]
	\label{lem:core-edge}
	Let \(0<\varepsilon<1/100\), and let \(Q\) be an \(\varepsilon\)-core
	of sufficiently large size \(b\). Let \(\bm{x}=(x_v)_{v\in V(Q)}\)
	be a nonnegative unit eigenvector for \(\rho(Q)\).
	If \(\rho(Q)\ge\sqrt b\), then
	$2b x_v^2\ge(1-2\varepsilon)d_Q(v)$ for every vertex
		\(v\in V(Q)\) with \(d_Q(v)<\varepsilon b\).
\end{lemma}

The girth of a graph is the length of its shortest cycle.
We use the following result of Erd\H{o}s \cite{Erdos59} to show that
\(\mathcal F_{H,k}\) is nonempty.
\begin{lemma}[Erd\H{o}s~\cite{Erdos59}]\label{Erdos59}
	For every pair of integers $g\ge3$ and $r\ge2$, there exists
	a graph with girth greater than $g$ and chromatic number
	at least $r$.
\end{lemma}

Let $[r]=\{1,2,\dots,r\}$ and denote by $\delta(G)$ and $\Delta(G)$ the minimum and maximum degrees of $G$.
We next estimate the spectral radius of a graph obtained from a complete
\(r\)-partite graph by adding and deleting a bounded number of edges. For brevity, let $K=K_{n_1,\dots,n_r}$ be of order $n$ with parts
$V_1,\dots,V_r$, where $|V_i|=n_i=\frac{n}{r}+o(n)$ for each $i\in[r]$ as $n\to\infty$.
 Let \(d=\sum_{i=1}^r(n_i-\frac{n}{r})^2\). 

\begin{lemma}\label{lem:loss}
	Let $G$ be a graph with no isolated vertices obtained from $K$ by deleting $q$ edges and adding $h$ edges each with at least one endpoint outside $V(K)$, where $q+h=O(1)$.
Then
\[
\rho(G)^2
=2\alpha\bigl(e(G)-q-h\bigr)-\alpha(2\alpha-1)d+o(1+d).
\]
\end{lemma}

\begin{proof}
	Set \(d_i=n_i-n/r\), so that \(\sum_i d_i=0\) and
	\(\sum_i d_i^2=d\). Let \(\bm{y}\) be a Perron vector of \(K\),
	normalized so that \(\max_{u\in V(K)}y_u=1\).
	Since vertices in the same part have the same neighborhood, their
	entries in \(\bm{y}\) are equal. Thus,
	the eigenvalue equation at \(v\in V_i\) gives
\begin{equation}\label{eq:vectorcount}
	\rho(K)y_v
	=\sum_{w\notin V_i}y_w
	=\sum_{w\in V(K)}y_w-n_i y_v.
\end{equation}
Summing the eigenvalue equations over all vertices counts each $y_v$ for $v\in V_i$ exactly $n-n_i=\alpha n-d_i$ times.
Hence
\[
\rho(K)\sum_{w\in V(K)}y_w
=\sum_{i=1}^r(n-n_i)\sum_{v\in V_i}y_v=\alpha n\sum_{w\in V(K)}y_w
-\sum_{i=1}^r d_i\sum_{v\in V_i}y_v.
\]
Since \((\rho(K)+n_i)y_v=\sum_{w\in V(K)}y_w\) for \(v\in V_i\),
the fraction of this sum contributed by \(V_i\) is \(n_i/(\rho(K)+n_i)\).
Dividing the last identity by the total sum and using \(\sum_i d_i=0\),
we obtain
	\[
	\alpha n-\rho(K)
	=\sum_{i=1}^r d_i
	\Big(\frac{n_i}{\rho(K)+n_i}-\frac{n/r}{\rho(K)+n/r}\Big)
	=\frac{\rho(K)}{\rho(K)+n/r}
	\sum_{i=1}^r\frac{d_i^2}{\rho(K)+n_i}.
	\]
	Note that $d_K(v)=n-n_i=\alpha n+o(n)$ for every \(v\in V_i\).
	By $\delta(K)\le\rho(K)\le\Delta(K)$,
	we have \(\rho(K)+n_i=(1+o(1))n\).
The identity above gives \(\alpha n-\rho(K)=(\alpha+o(1))d/n\).
	Since \(2e(K)=n^2-\sum_i n_i^2=\alpha n^2-d\), it follows that
\begin{equation}\label{eq:Kcount}
	2\alpha e(K)-\rho(K)^2
	=(\alpha n+\rho(K))(\alpha n-\rho(K))-\alpha d
	=\bigl[\alpha(2\alpha-1)+o(1)\bigr]d.
\end{equation}

	We next determine the effect of the edge changes. Let \(\bm{x}\) be a
	nonnegative Perron vector of \(G\), normalized so that
	\(x_{u^*}=\max_{u\in V(G)}x_u=1\).
	Since \(G[V(K)]\) has \(n\) vertices and \(e(K)-q\) edges,
	\[
	\frac{2(e(K)-q)}{n}
	\le \rho(G[V(K)]) \le \rho(G) \le \Delta(G)
	\le \max_i(n-n_i)+h.
	\]
The bounds on both sides of the inequality are $\alpha n+o(n)$, so $\rho(G)=\alpha n+o(n)$.
	For every \(v\notin V(K)\), the eigenvalue equation at \(v\) gives
	$
	\rho(G)x_v=\sum_{u\in N_G(v)}x_u\le d_G(v)\le h.
	$
	Thus \(x_v\le h/\rho(G)=O(n^{-1})<1\) for all sufficiently large \(n\).
	Hence \(u^*\in V(K)\).
	
	Write \(S_i=\sum_{w\in V_i}x_w\) and \(S=\sum_{w\in V(K)}x_w\).
	For $v\in V_i$ each edge modification incident to $v$ adds or removes one term bounded by $1$ within its neighbor sum. Since $q+h=O(1)$,
	\[
	\rho(G)x_v
	=\sum_{u\in N_G(v)}x_u
	=\sum_{u\in V(K)\setminus V_i}x_u+O(1)=S-S_i+O(1).
	\]
	
	It follows that $\rho(G)(x_v-x_u)=O(1)$ for any \(v,u\in V_i\). Therefore $x_v-x_u=O(n^{-1})$. This gives
	\(S_i=n_i x_v+O(1)\) and
	$(\rho(G)+n_i)x_v=S+O(1).$
	Taking \(v=u^*\) with \(x_v=1\) yields \(S=(1+o(1))n\).
	Thus \(x_v=1+o(1)\) uniformly on \(V(K)\).
	Similarly, \eqref{eq:vectorcount} and
	\(\max_{v\in V(K)}y_v=1\) give \(y_v=1+o(1)\)
	uniformly on \(V(K)\).	
We extend $K$ to $V(G)$ by adding isolated vertices and set $y_v=0$ at each of these vertices.
For each \(v\in V(G)\), the eigenvalue equations give
\[
\rho(G)x_vy_v=y_v\sum_{u\in N_G(v)}x_u,
\quad
\rho(K)x_vy_v=x_v\sum_{u\in N_K(v)}y_u.
\]
Summing over \(v\) and subtracting, we obtain
\[
\begin{aligned}
	(\rho(G)-\rho(K))\sum_{v\in V(G)}x_vy_v
	&=\sum_{uv\in E(G)}(x_u y_v+x_v y_u)
	-\sum_{uv\in E(K)}(x_u y_v+x_v y_u)\\
	&=\sum_{uv\in E(G)\setminus E(K)}(x_u y_v+x_v y_u)
	-\sum_{uv\in E(K)\setminus E(G)}(x_u y_v+x_v y_u)\\
	&=O(n^{-1})-(2q+o(1)).
\end{aligned}
\]
 As \(q+h=O(1)\) and
	\(\sum_{v\in V(G)}(x_vy_v)=(1+o(1))n\), 
	we obtain
$
	\rho(G)-\rho(K)=-\frac{2q}{n}+o(n^{-1}).
$
	Multiplying by \(\rho(G)+\rho(K)=2\alpha n+o(n)\) gives
	\(\rho(G)^2=\rho(K)^2-4\alpha q+o(1)\).
	Combining this with \eqref{eq:Kcount} and	\(e(K)=e(G)+q-h\), we conclude that
	$$
	\rho(G)^2
	=2\alpha\bigl(e(G)-q-h\bigr)-\alpha(2\alpha-1)d+o(1+d).
	$$
	This completes the proof.
\end{proof}

For a fixed edge count $m$, $s_F$ solving \eqref{eq:edgecount} may not be an integer. The lemma below permits comparison of $\lambda_F(s_F)$ across distinct families for this edge count.

\begin{lemma}\label{lem:analytic}
	For every $\mathcal F\in\mathcal F_{H,k}$, we have
$
	\lambda_F(s_F)^2=2\alpha(m-q-h)+o(1).
$
\end{lemma}

\begin{proof}
	First suppose that \(s\) is an integer. As $K=K_{s,\dots,s}$, we have $n_i=s=\frac{n}{r}$ for all $i$. So $d=0$.
	 Since \(e(F(s))=\binom{r}{2}s^2+h-q\), by Lemma~\ref{lem:loss} we obtain
\begin{equation}\label{Fcounts}
	\lambda_F(s)^2
	=2\alpha\bigl(e(F(s))-q-h\bigr)+o(1)
	=(r-1)^2s^2-4\alpha q+o(1).
\end{equation}

	We next consider real \(s\). Let \(Q_F(s)\) be the quotient matrix. Arrange the rows and columns of $Q_F(s)$ so that the $r$ blocks of unmarked vertices appear first. Counting neighbors gives
	\[
	\frac{Q_F(s)}{s}
	=\begin{pmatrix}
		A(K_r)&0\\
		C&0
	\end{pmatrix}+\frac1s B,
	\]
	where $B$ and $C$ are independent of $s$.
	Since $r\ge3$, the limiting matrix has $r-1$ as a simple eigenvalue with strictly largest modulus.
	 The analytic implicit function theorem gives
\[
\frac{\lambda_F(s)}{s}
=(r-1)+\frac{a}{s}+\frac{b}{s^2}+O(s^{-3})
\]
for some constants \(a\) and \(b\). Squaring and multiplying by \(s^2\)
yields
$
\lambda_F(s)^2=(r-1)^2s^2+c_1s+c_0+O(s^{-1})$. 
	By comparison with \eqref{Fcounts} for integer $s$ we obtain $c_1=0$ and $c_0=-4\alpha q$. For $m=\binom{r}{2}s_F^2+h-q$, we have
	\[
	\lambda_F(s_F)^2
	=(r-1)^2s_F^2-4\alpha q+O(s_F^{-1})
	=2\alpha(m-q-h)+o(1).
	\]
	This proves the lemma.
	\end{proof}

\begin{remark}\label{rem:ordering}
	Fix finitely many such families. For all sufficiently large \(m\),
	the order of their values \(\lambda_F(s_F)\), including ties, remains unchanged.
	
	Indeed, the proof of Lemma~\ref{lem:analytic} shows that
	\(\lambda_F(s)/s\) is analytic in \(1/s\) near zero.
	Since \(m=\binom{r}{2}s_F^2+h-q\), it follows that
	\(\lambda_F(s_F)/\sqrt m\) is analytic in \(1/\sqrt m\) near zero.
	For any two families, either their spectral values are equal for all
	sufficiently large \(m\), or the same family has the larger value
	for all such \(m\).
\end{remark}

\begin{lemma}\label{lem:max-construction}
 \(\mathcal F_{H,k}\) is nonempty and finite up to isomorphism.
For every \(\mathcal F\in\mathcal F_{H,k}\), we have $\chi(F(s))=k$ for all sufficiently large integers \(s\).
\end{lemma}

\begin{proof}
	Let $r\ge 3$ and $k\ge r+1$ be integers, and let $H$ be a color-critical graph with $\chi(H)=r+1$.
	By Lemma~\ref{Erdos59}, there exists a graph $G'$ of girth greater than $|V(H)|$ and chromatic number at least $k$. Deleting vertices one at a time if necessary, we may assume $\chi(G')=k$ and remove all isolated vertices.
	
	Let $G_K=K_{s,\ldots,s}\cup G'$, where the union is disjoint. We claim that $G_K$ is $H$-free. Indeed, let $C$ be a component of $H$ with $\chi(C)=r+1$. Then $C$ cannot be embedded in $K_{s,\ldots,s}$, because $\chi(C)=r+1$. It also cannot be embedded in $G'$, since $C$ contains a cycle of length at most $|V(H)|$, whereas $G'$ has girth greater than $|V(H)|$. As $C$ is connected, it cannot be embedded in $G_K$ either. Moreover, $\chi(G_K)=\max\{r,k\}=k$.
	
	 For \(G_K\), we have \(q=0\) and \(h=e(G')\). Hence, the minimum of $q+h$ exists and is at most $e(G')$. For any minimizing family, at most $2e(G')$ vertices are marked, so there are only finitely many such families up to isomorphism.
	
	Fix a minimizing family. For sufficiently large $s$, increasing $s$ merely adds copies of unmarked vertices within each partition class, so $\chi(F(s))$ is constant. If this constant is at least $k+1$, remove the same added edge for every $s$. Since $k>r$, such an added edge exists. Removing this edge preserves the $H$-free property and reduces the chromatic number by at most one. After deleting any newly created isolated vertices, we obtain another family satisfying all constraints, with a smaller value of $q+h$. This is a contradiction.
	Hence, $\chi(F(s))=k$ for all sufficiently large integers $s$.
\end{proof}

\section{Proofs of Theorems~\ref{th:main}
	and~\ref{th:structure}}

We first prove Theorem~\ref{th:structure} by combining the dense-core method with edge-spectral stability. Afterwards, we use Theorem~\ref{th:structure} together with Lemma~\ref{lem:loss} to establish Theorem~\ref{th:main}. Throughout this section, we fix \(\varepsilon=1/(100r)\).

\begin{lemma}\label{lem:core-extraction}
	Let \(H\) be a fixed color-critical graph with \(\chi(H)=r+1\ge4\)
	and let \(c\ge0\) be fixed. If \(G\) is an \(m\)-edge \(H\)-free
	graph with \(\rho(G)^2\ge 2\alpha m-c\), then \(G\) contains an \(\varepsilon\)-core \(Q\) without isolated vertices such that \(m-e(Q)=O(1)\) and
$\rho(Q)^2\ge \big(2\alpha-\frac{c}{m}\big)e(Q)$.
\end{lemma}

\begin{proof}
	Among all subgraphs of $G$ with no isolated vertices and at least $m/2$ edges, choose $Q$ to maximize
$
	\Phi(Q)+\frac{\varepsilon e(Q)}{4m}.
$
	Deleting isolated vertices leaves $\Phi(G)$ unchanged, so the choice of $Q$ gives
	\[
	\frac{\varepsilon(m-e(Q))}{4m}
	\le \Phi(Q)-\Phi(G).
	\]
	As $Q$ is $H$-free and $e(Q)\ge \frac{m}{2}$, Theorem~\ref{lem:llz-unrestricted} yields $\Phi(Q)\le\sqrt{2\alpha}$.
	Combining this with $\Phi(G)\ge\sqrt{2\alpha-c/m}$, we obtain
	\[
	\frac{\varepsilon(m-e(Q))}{4m}
	\le \sqrt{2\alpha}-\sqrt{2\alpha-c/m}
	=O(m^{-1}).
	\]
	Hence $m-e(Q)=O(1)$. Moreover, $\Phi(Q)\ge\Phi(G)$ implies
	$\rho(Q)^2\ge \big(2\alpha-\frac{c}{m}\big)e(Q).$
	
	It remains to show that $Q$ is an $\varepsilon$-core.
	Suppose not. Then $Q$ contains a subgraph $Q'$ with no isolated vertices satisfying \eqref{core}.
	Then
	$
	e(Q')>(1-\varepsilon)e(Q)>\frac{m}{2}.
	$
	By \eqref{core},
	\[
	\Phi(Q')-\Phi(Q)
	\ge \frac{\varepsilon(e(Q)-e(Q'))}{2e(Q)}
	> \frac{\varepsilon(e(Q)-e(Q'))}{4m}.
	\]
	Rearranging,
$
	\Phi(Q')+\frac{\varepsilon e(Q')}{4m}
	>
	\Phi(Q)+\frac{\varepsilon e(Q)}{4m},
	$
	contradicting the choice of $Q$.
\end{proof}

For the next three lemmas, let \(G\) and \(Q\) be as in
 Lemma~\ref{lem:core-extraction}. Since $Q\subseteq G$, $Q$ is $H$-free. By the Perron--Frobenius theorem, \(Q\) has a nonnegative unit eigenvector \(\bm{x}=(x_v)_{v\in V(Q)}\) corresponding to \(\rho(Q)\).

By Lemma~\ref{lem:stability}, there is a Tur\'an graph \(T\) on
a subset \(U\) of \(V(Q)\) such that \(d(Q,T)=o(e(Q))\).
Let \(U_1,\ldots,U_r\) be its parts.
Then \(|U_i|=|U|/r+O(1)\) 
and
\begin{equation}\label{eq:Qcount}
	e(Q)=e(T)+o(e(Q))=\big(\frac{\alpha}{2}+o(1)\big)|U|^2.
\end{equation}

For \(v\in V(Q)\), let \(d_U(v)=|N_Q(v)\cap U|\).
\begin{lemma}\label{lem:core-neighbors}
For every \(v\in V(Q)\), we have
	\(d_U(v)\ge \big(1-\frac{9}{8r}\big)|U|\) and \(x_v^2=\Omega(|U|^{-1})\).
\end{lemma}	

\begin{proof}
	By the eigenvalue equation, we have
$\rho(Q)	=2\sum_{vw\in E(Q)}x_vx_w.$	
Combining the Cauchy--Schwarz inequality and \(\sum_{v\in V(Q)}x_v^2=1\), we obtain
	\begin{equation}\label{eq:core-extra-edges}
	2\sum_{vw\in E(Q)\setminus E(T)}x_vx_w
	\le 2\sqrt{|E(Q)\setminus E(T)|
		\sum_{vw\in E(Q)\setminus E(T)}x_v^2x_w^2}
	\le \sqrt{2d(Q,T)}=o(|U|).
\end{equation}
The last inequality follows from
	$2\sum_{\{v,w\}\in \binom{V(Q)}{2}}x_v^2x_w^2
	=\big(\sum_{v\in V(Q)}x_v^2\big)^2
	-\sum_{v\in V(Q)}x_v^4
	\le 1.
	$
	
	From Lemma \ref{lem:core-extraction} and \eqref{eq:Qcount},
	 we have
	\(\rho(Q)\ge(\alpha-o(1))|U|\). On the other hand, \eqref{eq:core-extra-edges} gives
	\[
		\rho(Q)
		\le 2\sum_{vw\in E(T)}x_vx_w+o(|U|)
		=\big(\sum_{v\in U}x_v\big)^2
		-\sum_{i=1}^r\big(\sum_{v\in U_i}x_v\big)^2+o(|U|).
	\]
	
Hence
$\rho(Q)\le \alpha\big(\sum_{v\in U}x_v\big)^2+o({|U|}),$
where
	$
	\sum_{i=1}^r\big(\sum_{v\in U_i}x_v\big)^2
	\ge \frac1r\big(\sum_{v\in U}x_v\big)^2.
	$
	The above bounds on $\rho(Q)$ give
	\(\big(\sum_{v\in U}x_v\big)^2\ge |U|-o(|U|)\).	
	Since \(\sum_{v\in U}x_v\le\sqrt{|U|}\), it follows that
	\(\sum_{v\in U}x_v=(1-o(1))\sqrt{|U|}\).
Let $\bm{y}$ be the vector with entry $1/\sqrt{|U|}$ on $U$ and zero elsewhere.
Then
	\[
	\|\bm{x}-\bm{y}\|_2^2=	\|\bm{x}\|_2^2+	\|\bm{y}\|_2^2-2\bm{x}^{\top}\bm{y}
	=2-\frac{2}{\sqrt{|U|}}\sum_{v\in U}x_v=o(1).
	\]
By \eqref{eq:Qcount} and \(d(Q,T)=o(e(Q))\), we have
\[
\Delta(Q)\le \Delta(T)+d(Q,T)
=O(|U|)+o(e(Q))=o(e(Q)).
\]
Since \(2\alpha>1\), Lemma \ref{lem:core-extraction} gives
\(\rho(Q)\ge\sqrt{e(Q)}\) for sufficiently large \(m\).
Thus Lemma~\ref{lem:core-edge} yields
\(2e(Q)x_v^2\ge(1-2\varepsilon)d_Q(v)\) for every \(v\in V(Q)\).
By the eigenvalue equation at $v$ and the Cauchy--Schwarz inequality,
$$
	\rho(Q)x_v
	=\sum_{w\in N_Q(v)}y_w
	+\sum_{w\in N_Q(v)}(x_w-y_w)
\le \frac{d_U(v)}{\sqrt{|U|}}
	+\sqrt{d_Q(v)}\,\|\bm{x}-\bm{y}\|_2.
$$
Since $d_U(v)\le d_Q(v)$ and $\|\bm{x}-\bm{y}\|_2=o(1)$, we obtain
\[
\frac{d_U(v)}{|U|}+o(1)
\ge \frac{\rho(Q)^2x_v^2}{d_Q(v)}
\ge (1-2\varepsilon)\big(\alpha-\frac{c}{2m}\big),
\]
where the last inequality follows from
Lemma~\ref{lem:core-extraction} and the above lower bound on \(x_v^2\).
Since \(2\varepsilon\alpha<\frac{1}{8r}\) and \(\alpha=1-\frac1r\), it follows that
$
d_U(v)\ge \big(1-\frac{9}{8r}\big)|U|.
$

Finally, \(d_Q(v)\ge d_U(v)\) and \(e(Q)=\Theta(|U|^2)\), so the
same core estimate gives \(x_v^2=\Omega(|U|^{-1})\).
This proves the lemma.
\end{proof}

For each \(i\in[r]\), let
$
V_i=\Big\{v\in V(Q): |N_Q(v)\cap U_i|\le \frac{|U|}{8r}\Big\}.
$
	
\begin{lemma}\label{lem:core-parts}
The sets $V_1,\dots,V_r$ partition $V(Q)$. Each $V_i$ is independent in $G$ and satisfies
$
|V_i|=(1+o(1))\frac{|U|}{r}.
$

\end{lemma}
	
\begin{proof}
Let $t=|V(H)|$, and let $e$ be a critical edge of $H$.
Then $\chi(H-e)=r$. In any proper $r$-coloring of $H-e$,
the endpoints of $e$ have the same color. Otherwise the coloring
would extend to a proper $r$-coloring of $H$. Thus $H$ is a subgraph
of the graph obtained from $K_{t,\dots,t}$ by adding one edge
inside a part.

We first show that if $A_i\subseteq U_i$ and $|A_i|\ge |U|/(8r)$ for all $i\in[r]$, then $Q$ contains a copy of $K_{t,\dots,t}$ with $t$ vertices taken from each $A_i$.
There are $\Omega(|U|^{rt})$ ways to choose $t$ vertices from each $A_i$.
Each missing cross-edge invalidates $O(|U|^{rt-2})$ selections.
As $d(Q,T)=o(|U|^2)$, the total number of selections eliminated by all missing cross-edges is $o(|U|^{rt})$.
Hence, for sufficiently large $|U|$, some selection has all required cross-edges in $Q$, giving the desired $K_{t,\dots,t}$.

If $v\in V(Q)$ and $v\notin \bigcup_{i=1}^r V_i$, then by the definition of $V_i$, $|N_Q(v)\cap U_i|>|U|/(8r)$ for all $i\in[r]$.
Applying the preceding observation to $A_i=N_Q(v)\cap U_i$,
we obtain a copy of $K_{t,\dots,t}$ inside $N_Q(v)$.
Since \(v\) is adjacent to every vertex of this copy, replacing one
vertex in its first part by \(v\) preserves all cross-edges and
supplies an edge inside that part. The resulting subgraph contains
\(H\), contradicting that \(Q\) is \(H\)-free.
 Thus $v\in \bigcup_{i=1}^r V_i$.
 Moreover, let $v\in V_i$ and $j\ne i$. By Lemma \ref{lem:core-neighbors} and $|U_k|=|U|/r+O(1)$, we have
 \[
 |N_Q(v)\cap U_j|
 \ge d_U(v)-\frac{|U|}{8r}-\sum_{k\in[r]\setminus\{i,j\}}|U_k|
 \ge \frac{3|U|}{4r}-O(1)
 \]
 for sufficiently large $|U|$. It follows that $v\notin V_j$.
 Hence every $v\in V(Q)$ lies in exactly one $V_i$.
 Thus the sets \(V_i\) partition \(V(Q)\).

Suppose $v,w\in V_i$ and $vw\in E(G)$.
Let $A_i=U_i\setminus\{v,w\}$ and $A_j=N_Q(v)\cap N_Q(w)\cap U_j$ for $j\ne i$.
Then
\[
|A_j|
\ge |N_Q(v)\cap U_j|+|N_Q(w)\cap U_j|-|U_j|
\ge 2\big(\frac{3|U|}{4r}-O(1)\big)-|U_j|\ge \frac{|U|}{8r},
\]
when $|U|$ is sufficiently large.
By the counting argument, $Q$ contains a copy of $K_{t,\dots,t}$ with $t$ vertices in each $A_j$.
Substitute $v$ and $w$ for two vertices in its $i$-th part.
Every selected vertex from the remaining parts is adjacent to both $v$ and $w$ in $Q$, so all cross-edges are present in $G$.
Together with $vw$, this yields a complete $r$-partite graph with one extra edge within a part.
This subgraph contains a copy of $H$, contradicting that $G$ is $H$-free.
Hence $V_i$ is independent in $G$.

Finally, each vertex of $U_i\setminus V_i$ belongs to some $V_j$ with $j\ne i$.
It has at most $|U|/(8r)$ neighbors in $U_j$. Hence it is incident to $\Omega(|U|)$ edges of $T$ missing from $Q$.
By Lemma~\ref{lem:core-neighbors}, every vertex in $V(Q)\setminus U$ has $\Omega(|U|)$ edges to $U$, none belonging to $T$.
Since $d(Q,T)=o(|U|^2)$ and each edge is counted at most twice, $|U_i\setminus V_i|=o(|U|)$ and $|V(Q)\setminus U|=o(|U|)$.
A vertex in $V_i\setminus U_i$ is either outside $U$ or contained in $U_j\setminus V_j$ for some $j\ne i$.
Because $r$ is fixed, $|V_i\setminus U_i|=o(|U|)$. Therefore
$
|V_i|=|U_i|+o(|U|)=(1+o(1))\frac{|U|}{r},
$
which proves the lemma.
\end{proof}

	Let \(K\) be the complete \(r\)-partite graph with parts
	\(V_1,\ldots,V_r\) given by Lemma~\ref{lem:core-parts}.

\begin{lemma}\label{lem:core-distance}
$e(K)-e(Q)=O(1)$.
\end{lemma}

\begin{proof}
By Lemma \ref{lem:core-parts}, we have $Q\subseteq K$. Define
$W=\sum_{vw\in E(K)\setminus E(Q)}x_v^2x_w^2$
and
 $p_i=\sum_{v\in V_i}x_v^2.$
Since $\sum_{i=1}^r p_i=1$,
$
2\sum_{i<j}p_i p_j=1-\sum_{i=1}^r p_i^2\le 1-\frac1r=\alpha.
$
By the eigenvalue equation and the Cauchy--Schwarz inequality, we have
\[
\rho(Q)^2
\le 4e(Q)\sum_{vw\in E(Q)}x_v^2x_w^2
=4e(Q)\big(\sum_{i<j}p_i p_j-W\big)
\le 2\alpha e(Q)-4e(Q)W.
\]
Comparing with Lemma \ref{lem:core-extraction} gives $4e(Q)W\le c\,e(Q)/m\le c$.
By Lemma \ref{lem:core-neighbors}  and \eqref{eq:Qcount}, every missing edge contributes
$\Omega(|U|^{-2})=\Omega(e(Q)^{-1})$ to $W$.
Since $W=O(e(Q)^{-1})$, there are $O(1)$ missing edges.
Hence $e(K)-e(Q)=O(1)$.
This completes the proof.
\end{proof}

\begin{proof}[\textbf{\upshape Proof of Theorem~\ref{th:structure}}]
	We may assume that \(G\) contains no isolated vertices.
	Let \(Q\) be the \(\varepsilon\)-core provided by Lemma~\ref{lem:core-extraction}, and let \(K\) denote the complete \(r\)-partite graph with parts \(V_1,\dots,V_r\) from Lemma~\ref{lem:core-parts}.
	Write \(n=|V(K)|=|V(Q)|\) and \(n_i=|V_i|\) for each \(i\in[r]\).
	By Lemma~\ref{lem:core-parts}, each \(V_i\) is independent in \(G\) and
$
	n=\sum_{i=1}^r n_i=(1+o(1))|U|.
$
	It follows that \(n_i=n/r+o(n)\) for all \(i\in[r]\).
	Define \(q=|E(K)\setminus E(G)|\) and \(h=|E(G)\setminus E(K)|\).
	Since \(Q\subseteq G\) and \(Q\subseteq K\), Lemmas~\ref{lem:core-extraction} and~\ref{lem:core-distance} yield
	\[
	q+h=d(G,K)
	\le \bigl(m-e(Q)\bigr)+\bigl(e(K)-e(Q)\bigr)=O(1).
	\]
	As each \(V_i\) is independent in \(G\), every edge in \(E(G)\setminus E(K)\) has at least one endpoint outside \(V(K)\).
	Set \(d=\sum_{i=1}^r(n_i-n/r)^2\).
	From Lemma~\ref{lem:loss} and the hypothesis \(\rho(G)^2\ge 2\alpha m-c\),
	\[
	2\alpha(q+h)+
	\bigl[\alpha(2\alpha-1)+o(1)\bigr]d
	\le c+o(1).
	\]
	Because \(r\ge3\), we have \(\alpha(2\alpha-1)>0\).
	This forces \(d=O(1)\), so \(n_i=n/r+O(1)\) for each \(i\in[r]\).
	The proof is complete.
\end{proof}

\begin{proof}[\textbf{\upshape Proof of Theorem~\ref{th:main}}]
	We assume $G$ has no isolated vertices. Let $t$ denote the minimum
	of $q+h$ over all families $\{F(s)\}_s$ such that $F(s)$ is
	$H$-free and $\chi(F(s))\ge k$ for all sufficiently large integers $s$.
	By Lemma~\ref{lem:max-construction}, $\mathcal F_{H,k}$ is
	nonempty and finite up to isomorphism.
	As $q+h=t$ for every family in $\mathcal F_{H,k}$, taking the
	maximum in Lemma~\ref{lem:analytic} gives
	$
	\rho_{H,k}(m)^2=2\alpha(m-t)+o(1).
	$
	It suffices to consider \(G\) with \(\rho(G)\ge \rho_{H,k}(m)\).
	Then \(\rho(G)^2\ge 2\alpha m-c\) for a constant
	\(c=2\alpha t+1\).

		Let \(K\) be given by Theorem~\ref{th:structure},
		and adopt the notation used in its proof.
		Then \(q+h=O(1)\) and \(n_i=n/r+O(1)\) for every \(i\in[r]\).
	Because each \(V_i\) is independent in \(G\), every edge counted
	by \(h\) has an endpoint outside \(V(K)\).
	For each sufficiently large integer \(s\), form \(F(s)\) by changing
	the number of unmarked vertices in each part until every part has
	size \(s\). Keep all marked vertices and edge changes fixed, so
	\(q\) and \(h\) do not change.
	Within each part, the unmarked vertices are pairwise nonadjacent and
	have the same neighborhood. Changing their number therefore preserves
	the chromatic number, so \(\chi(F(s))=\chi(G)\ge k\).
	
	Since \(q+h=O(1)\) and \(n_i\) is sufficiently large, each $V_i$
	contains at least \(|V(H)|\) unmarked vertices.
	Any copy of \(H\) in \(F(s)\) would yield a copy in \(G\) by replacing
	its unmarked vertices with distinct unmarked vertices from the
	corresponding parts of \(K\) and keeping all other vertices fixed.
	Thus \(F(s)\) is \(H\)-free, and the definition of \(t\) gives
	\(q+h\ge t\).
	
	Recall that \(d=\sum_{i=1}^r(n_i-n/r)^2\).
		Since \(n_i=n/r+O(1)\) for every \(i\in[r]\), we have \(d=O(1)\).
	By Lemma~\ref{lem:loss} and
	\(\rho(G)\ge \rho_{H,k}(m)\), we have
$
		2\alpha(q+h-t)+\alpha(2\alpha-1)d\le o(1).
	$
		Since \(q+h\ge t\) and \(\alpha(2\alpha-1)>0\), we obtain
		\(q+h-t=o(1)\) and \(d=o(1)\).
		As both \(q+h-t\) and
	$
		rd=\sum_{i<j}(n_i-n_j)^2
	$
		are nonnegative integers, it follows that \(q+h=t\)
		and \(d=0\) for sufficiently large \(m\).
	Thus $\{F(s)\}_s\in\mathcal F_{H,k}$,
		and all parts of \(K\) have the same size.
	Since $G$ has $m$ edges, this common part size satisfies
	\eqref{eq:edgecount} and hence equals $s_F$.
	Therefore $G\cong F(s_F)$.
	
	It follows that $\rho(G)=\lambda_F(s_F)\le \rho_{H,k}(m)$,
	with equality if and only if $\lambda_F(s_F)=\rho_{H,k}(m)$.
	Conversely, suppose a family $\{F(s)\}_s\in\mathcal F_{H,k}$
	satisfies $s_F\in\mathbb N$ and $\lambda_F(s_F)=\rho_{H,k}(m)$.
	Then $F(s_F)$ is $H$-free
	by the definition of $\mathcal F_{H,k}$,
	has $m$ edges by \eqref{eq:edgecount},
	and has chromatic number $k$ by Lemma~\ref{lem:max-construction}.
	Since $\rho(F(s_F))=\lambda_F(s_F)=\rho_{H,k}(m)$, equality holds.
	
	Finally, by Remark~\ref{rem:ordering}, some fixed family attains
	the maximum for all sufficiently large $m$.
	For this family, if we set $m=\binom{r}{2}s^2+h-q$ with $s$
	a sufficiently large integer, then $s_F=s$.
	Hence the bound is attained for infinitely many values of $m$.
\end{proof}

\section[Proofs of the corollaries]{Proofs of the Corollaries \ref{cor:four}, \ref{cor:generalized-books}, and \ref{cor:wheels}}

	By Theorem~\ref{th:main}, it suffices in each case to identify the
	maximizing families in \(\mathcal F_{H,k}\). Fix a family in
	\(\mathcal F_{H,k}\) and take \(s\) to be a sufficiently large integer.
Let \(V_1,\ldots,V_r\) be the parts of \(K_{s,\ldots,s}\)
used to construct \(F(s)\).

	Let $Z$ denote the set of new vertices. Coloring each \(V_i\) with color $i$ 
	and assigning distinct new colors to the vertices of $Z$ shows that \(|Z|\ge k-r\).
	Every \(z\in Z\) has degree at least \(k-1\). Indeed, if \(d_{F(s)}(z)\le k-2\), then any \((k-1)\)-coloring of \(F(s)-z\) extends to \(F(s)\). Hence deleting $z$ preserves both $H$-freeness and the chromatic lower bound. Removing this vertex for all sufficiently large $s$, along with any isolated vertices that arise, produces a family with smaller \(q+h\), which is a contradiction. Counting the added edges incident to an arbitrary subset \(S\subseteq Z\) now yields
	\begin{equation}\label{eq:added-edges-at-S}
		h\ge \sum_{z\in S}d_{F(s)}(z)-e(F(s)[S])
		\ge |S|(k-1)-\binom{|S|}{2}.
	\end{equation}
Suppose first that \(k=r+1\). By~\eqref{eq:added-edges-at-S}, we have \(h\ge 2r-1\) if
\(|Z|\ge2\), and \(h\ge 3r-3\) if \(|Z|\ge3\).
In particular, if \(Z=\{z\}\),
we show that \(z\) has exactly one neighbor in each part. One unmarked vertex from each part forms an \(r\)-clique. Since
every original vertex is adjacent to the chosen vertices in the
other parts, any \(r\)-coloring of the original vertices assigns
one distinct color to each part. If \(z\) is the only new vertex,
it must meet every part. Keeping just one neighbor \(a_i\) in each
\(V_i\) still prevents an \(r\)-coloring, so minimality gives
\(N_{F(s)}(z)=\{a_1,\ldots,a_r\}\).
For any such one-vertex construction, let $R=F(s)[N_{F(s)}(z)]$. Then
\begin{equation}\label{eq:one-vertex-embedding}
	H\subseteq F(s)
	\quad\Longleftrightarrow\quad
	H[N_H(v)]\subseteq R\text{ for some }v\in X(H).
\end{equation}
Suppose \(F(s)\) contains a copy of \(H\). Since \(F(s)-z\) is \(r\)-partite, any copy of \(H\) must use \(z\).
Let \(v\) be the vertex mapped to \(z\). Then \(\chi(H-v)=r\),
and the neighbors of \(v\) must use all \(r\) colors in any
\(r\)-coloring of \(H-v\). Since \(z\) has exactly \(r\) neighbors,
we have \(v\in X(H)\), and \(N_H(v)\) maps onto \(V(R)\).
Conversely, suppose $H[N_H(v)]$ embeds in $R$ for some $v\in X(H)$. In a proper $r$-coloring of $H-v$, the neighbors of $v$ have distinct colors, so their images assign the color classes to distinct parts. Map $v$ to $z$ and the remaining vertices to distinct unmarked vertices in their assigned parts. All required cross-edges incident with these unmarked vertices are present, so the embedding extends to $H$.
For the minimizing family considered above, every deleted edge $e$ has both endpoints in $V(R)$. Suppose otherwise. As $R$ is unchanged for $F(s)+e$, $F(s)+e$ is \(H\)-free by \eqref{eq:one-vertex-embedding} and has chromatic number at least $ r+1$, with $q+h$ strictly smaller, a contradiction.

\begin{proof}[ \textbf{\upshape Proof of Corollary~\ref{cor:four}}]
	\smallskip
	\noindent\textbf{Case~(i).}
	If $X(H)=\varnothing$, then $J_{r,s}$ is $H$-free by
	\eqref{eq:one-vertex-embedding}. It satisfies $\chi(J_{r,s})=r+1$ and has
	$q+h=r$. The degree bound implies $r$ is the minimal value.
	Since $r<2r-1$, $F(s)$ has exactly one new vertex and no deletions,
	so it is isomorphic to $J_{r,s}$.
	
	\smallskip
	\noindent\textbf{Case~(ii).}
	Suppose $X(H)\ne\varnothing$ and $K_{r+1}\subseteq H$.
	Setting $R=K_r$ in \eqref{eq:one-vertex-embedding} shows that
	$J_{r,s}$ contains $H$. Deleting the edge $a_1a_2$ breaks the unique
	$(r+1)$-clique, so $A_{r,s}$ is $H$-free. Its new vertex still has
	a neighbor in each part, so $\chi(A_{r,s})=r+1$. Since $r+1<2r-1$,
	$F(s)$ has one new vertex and exactly one deletion among the edges
	between its neighbors. Hence it is $A_{r,s}$ up to isomorphism.
		In each case the minimizing family is unique, so the bound and its
		equality condition follow from Theorem~\ref{th:main}.

\end{proof}
For the cases \(k\ge r+2\), we employ the following coloring claims. Suppose \(\chi(F(s))\ge k\), \(|Z|=k-r\), and every vertex of $Z$ has exactly one neighbor in each \(V_i\). Then all vertices of $Z$ share the same neighbors \(a_1,\dots,a_r\) within the original parts, and these neighbors form a clique.
To verify the first claim, assume \(x,y\in Z\) have distinct neighbors in some \(V_i\). Begin by coloring each \(V_j\) uniformly with color $j$. Assign a fresh color to the neighbor of $x$ in \(V_i\), assign this same fresh color to $y$, and assign color $i$ to $x$. The remaining \(|Z|-2\) vertices of $Z$ receive pairwise distinct fresh colors. This yields a \((k-1)\)-coloring, a contradiction.
For the second claim, suppose the edge \(a_ia_j\) is absent. Assign one common fresh color to \(a_i\) and \(a_j\), and assign colors $i$ and $j$ to two distinct vertices of $Z$. The remaining vertices in $Z$ require only \(|Z|-2\) further fresh colors, which again produces a \((k-1)\)-coloring, a contradiction.

	\begin{proof}[\textbf{\upshape Proof of Corollary~\ref{cor:generalized-books}}]
	Let \(\ell=k-r\). When \(\ell=1\), the result follows from
		Corollary~\ref{cor:four}\textup{(i)}, since \(X(B_{r,t})=\varnothing\)
		and \(J_{r,s}^{(1)}=J_{r,s}\).  Therefore, it suffices to consider \(2\le\ell\le t-1\).
		
		In \(J_{r,s}^{(\ell)}\), the new vertices together with
		\(a_1,\ldots,a_r\) form a \(K_{r+\ell}\), and coloring the original
		parts separately and the new vertices with \(\ell\) further colors
		shows that \(\chi(J_{r,s}^{(\ell)})=k\).
		Every \(r\)-clique has at most \(\ell\) common neighbors. Indeed, an
		\(r\)-clique in the original parts meets every part and thus has no
		original common neighbor. Suppose an \(r\)-clique \(Q\) contains a new vertex \(z\).
		Exactly \(r-1\) of the \(r+\ell-1\) neighbors of \(z\) lie in \(Q\),
		so \(Q\) has at most \(\ell\) common neighbors. Since \(\ell<t\), the graph is \(B_{r,t}\)-free.
		This construction satisfies \(q=0\) and \(h=r\ell+\binom{\ell}{2}\).
		
		Consider a family minimizing \(q+h\). Since \(|Z|\ge\ell\), setting \(|S|=\ell\) in \eqref{eq:added-edges-at-S} gives \(h\ge r\ell+\binom{\ell}{2}\). The preceding construction achieves this value of \(q+h\), so equality holds and \(q=0\). If \(|Z|>\ell\), taking \(|S|=\ell+1\) would raise the lower bound by \(r-1\), a contradiction. Hence \(|Z|=\ell\).
		Equality in \eqref{eq:added-edges-at-S} with \(S=Z\)
		implies that \(Z\) induces a clique and every new vertex has degree \(k-1\).
		 Each new vertex therefore has exactly \(k-\ell=r\) original neighbors.
		  If some \(z\in Z\) had no neighbor in \(V_i\), \(z\) may receive color \(i\) from \(V_i\).
		   Assigning distinct fresh colors to the remaining \(\ell-1\) new vertices then yields a \((k-1)\)-coloring.
		    Thus each new vertex has exactly one neighbor in each part.
		     By the coloring claims, this neighbor coincides across all new vertices within each fixed part.
		      Consequently, \(\{J_{r,s}^{(\ell)}\}_s\) is the unique minimizing family up to isomorphism. 
		    The result follows from Theorem~\ref{th:main}.

	\end{proof}

\begin{proof}[ \textbf{\upshape Proof of Corollary~\ref{cor:wheels}}]
	\noindent\textbf{Part~\textup{(i)}.} Suppose that \(k=r+1\).
	Let \(H=K_{r-2}\vee C_{2j+1}\) with \(j\ge2\).
	Then \(X(H)=V(C_{2j+1})\) and \(H[N_H(v)]\cong K_r-e\) for every
	\(v\in X(H)\), where \(e\in E(K_r)\). Suppose \(z\) is the unique new vertex and has exactly one neighbor in
	each part. By \eqref{eq:one-vertex-embedding}, \(F(s)\) contains \(H\)
	if and only if \(R\) contains \(K_r-e\). Since $|V(R)|=r$,
	this holds if and only if at most one edge is missing from \(R\).
	In \(D_{r,s}\), both \(a_1a_2\) and \(a_1a_3\) are deleted, so
	\(D_{r,s}\) is \(H\)-free. In any proper $r$-coloring of \(D_{r,s}-z\), the $r$ neighbors
	of $z$ have distinct colors. Thus $z$ requires one additional
	color, giving \(\chi(D_{r,s})=r+1\). Thus the minimum of \(q+h\) is at most \(r+2\).
	
	Consider a family attaining this minimum. If \(F(s)\) has just one
	new vertex, then \(h=r\), so exactly two edges are deleted among
	its neighbors. If these edges share an endpoint, then
	\(F(s)\cong D_{r,s}\). Disjoint deletions are possible only for
	\(r\ge4\). If \(F(s)\) has at least two new vertices, then
	\(2r-1\le h\le q+h\le r+2\), forcing \(r=3\), \(h=5\), and \(q=0\).
	Three new vertices would be incident with at least six edges.
	Thus there are exactly two new vertices. Each has degree at least
	three, so the five added edges must join these vertices to each
	other and each of them to two original vertices.

	For \(r\ge4\), suppose the deleted edges are \(a_1a_2\) and
	\(a_3a_4\), where \(a_i\in V_i\). For integer \(s\), let
	\(\bm{x}\) be the positive unit Perron vector of \(F(s)\).
	Swapping $V_1$ with $V_4$ and $V_2$ with $V_3$ interchanges the two missing edges and yields an automorphism of $F(s)$. Thus $x_{a_1}=x_{a_4}$.
	Since \(D_{r,s}=F(s)+a_3a_4-a_3a_1\), we have
	\[
	\bm{x}^{\top}A(D_{r,s})\bm{x}
	=\rho(F(s))+2x_{a_3}(x_{a_4}-x_{a_1})
	=\rho(F(s)).
	\]
	However,
	\[
	(A(D_{r,s})\bm{x})_{a_4}
	=\rho(F(s))x_{a_4}+x_{a_3}
	>\rho(F(s))x_{a_4}.
	\]
	Thus
	\(\rho(D_{r,s})>\rho(F(s))\). Both families have
	\(m=\binom r2s^2+r-2\), so Remark~\ref{rem:ordering} gives
	\(\lambda_D(s)>\lambda_F(s)\) for all sufficiently large real \(s\).
	
	It remains to consider \(r=3\). First assume that \(s\) is an integer.
	Let \(z\) be the new vertex of \(D_{3,s}\). Define a vector
	\(\bm{x}\) by \(x_z=3/(2s)\) and \(x_v=1\) for every
	\(v\in V(D_{3,s})\setminus\{z\}\).
	
	By the Rayleigh quotient, we have
	\[
	\begin{aligned}
		\rho(D_{3,s})
		\ge \frac{\bm{x}^{\top}A(D_{3,s})\bm{x}}
		{\bm{x}^{\top}\bm{x}}
		=\frac{6s^2-4+9/s}{3s+9/(4s^2)}
		\ge 2s-\frac{4}{3s}+\frac{3}{2s^2}.
	\end{aligned}
	\]
	Since \(m=3s^2+1\) and \(n=3s\), we obtain
	\[
	\rho(D_{3,s})^2
	\ge 4s^2-\frac{16}{3}+\frac6s
	=\frac43(m-5)+\frac{18}{n}.
	\]
	
	Now suppose that \(F(s)\) has two new vertices \(z_1, z_2\).
	Let \(\bm{y}\) be a Perron
	vector satisfying $\max_{v} y_v = 1$. By the proof of Lemma~\ref{lem:loss}, we have
	\(y_v=1+o(1)\) for every \(v\in V(K_{s,s,s})\), and
	\(\rho(F(s))=2s+o(s)\).
	
	Since $z_1$ and $z_2$ are adjacent and each has two neighbors in $K_{s,s,s}$, summing their eigenvalue equations yields
	$
	(\rho(F(s))-1)(y_{z_1}+y_{z_2})=4+o(1).
	$
	Summing over \(V(K_{s,s,s})\), we obtain
	\[
	(\rho(F(s))-2s)\sum_{v\in V(K_{s,s,s})}y_v
	=2(y_{z_1}+y_{z_2}).
	\]
	Since \(\sum_{v\in V(K_{s,s,s})}y_v=(1+o(1))n\), it follows that
	\[
	\rho(F(s))^2-4s^2
	=\frac{(8+o(1))(\rho(F(s))+2s)}{n(\rho(F(s))-1)}
	=\frac{16+o(1)}{n}.
	\]
	As \(m=3s^2+5\), we have
	$
	\rho(F(s))^2=\frac43(m-5)+\frac{16+o(1)}{n}.
	$
	
	By the analyticity from Lemma~\ref{lem:analytic}, both estimates continue to hold for \(\lambda_D(s)\) and \(\lambda_F(s)\) for all sufficiently large real $s$.
	Since \(n=(1+o(1))\sqrt{3m}\) in both cases, we have
	$
	\lambda_D(s_D)^2-\lambda_F(s_F)^2
	\ge( 2+o(1))/\sqrt{3m}>0.
	$
	Thus $\{D_{3,s}\}_s$ is the unique maximizing family
	up to isomorphism. The equality statement follows from
	Theorem~\ref{th:main}.

		\smallskip
		\noindent\textbf{Part~\textup{(ii)}.}
	Let \(r=3\) and \(5\le k\le 2j+1\), and let \(uv\) denote the edge identified between \(K_k\) and \(K_{s,s,s}\) in \(L_{k,s}\). Any \(k\)-coloring of \(K_k\) extends to \(K_{s,s,s}\): assign to the parts containing \(u\) and \(v\) the colors already used for \(u\) and \(v\), and assign a third color to the remaining part. Hence \(\chi(L_{k,s})=k\).
	
	Deleting \(u\) and \(v\) disconnects the two subgraphs. 
	As \(W_{2j+2}\) is \(3\)-connected, any copy of \(W_{2j+2}\) must lie entirely inside \(K_{s,s,s}\) or inside \(K_k\).
	The former is \(3\)-colorable, while the wheel \(W_{2j+2}\) needs four colors.
	The latter has only \(k<2j+2\) vertices.
	Thus \(L_{k,s}\) is \(W_{2j+2}\)-free. Since \(uv\) is the unique shared edge,
	 this construction satisfies \(q=0\) and \(h=\binom{k}{2}-1\).
			Now consider a family minimizing \(q+h\). Since \(L_{k,s}\) is
			admissible and has \(\binom{k}{2}-1\) added edges and no deleted
			edges, we have \(q+h\le\binom{k}{2}-1\).
		And \(|Z|\ge k-3\). If \(|Z|\ge k-1\), then
		\eqref{eq:added-edges-at-S} with \(|S|=k-1\) gives
		\(h\ge\binom{k}{2}\). We consider the two remaining possibilities.
	
			Suppose first that \(|Z|=k-3\). Then \(Z\) induces a clique and
			every vertex of \(Z\) has a neighbor in each part. Otherwise, two
			nonadjacent new vertices could share a color, or a new vertex could
			use the color of a part it misses. Either choice would give a
			\((k-1)\)-coloring. Hence
			\[
			h\ge \binom{k-3}{2}+3(k-3)=\binom{k}{2}-3.
			\]
			
			Fix \(z\in Z\) and choose one neighbor of \(z\) in each part.
		If these three neighbors have at least two edges between them,
		 name them \(a,b,c\) so that edges $ab$ and $bc$ exist. Since \(s\) is
			sufficiently large, there is an \(a\)-\(c\) path of length \(2j-1\)
			alternating between their parts, with all internal vertices unmarked.
			Every vertex of this path is adjacent to \(b\). Adding \(cz\) and
			\(za\) gives a cycle of length \(2j+1\) in the neighborhood of \(b\),
			and hence a forbidden wheel. Thus at least two edges among the three
			chosen neighbors are missing, so \(q\ge2\).
			Since \(q+h\le\binom{k}{2}-1\), the lower bound on \(h\) is attained.
			Each new vertex therefore has exactly one neighbor in each part.
			As \(|Z|=k-3\ge2\), the coloring observation implies that these
			three neighbors form a triangle, a contradiction.
			
			It follows that \(|Z|=k-2\). Taking \(S=Z\)
			in~\eqref{eq:added-edges-at-S} gives \(h\ge\binom{k}{2}-1\).
			Thus \(q=0\) and equality holds in~\eqref{eq:added-edges-at-S}.
			In particular, \(Z\) induces a clique and each new vertex has
			exactly two original neighbors.
		
			Color each \(V_i\) with color \(i\).
			Since each new vertex has exactly two original neighbors, at least one color from \(\{1,2,3\}\) is available for it. If we assign distinct available colors to two new vertices and give each of the remaining \(k-4\) new vertices a new color, we get a \((k-1)\)-coloring. Thus every new vertex has exactly one available color, and this color is the same for all. Relabel the parts so that this color is \(3\).
			Each new vertex has one neighbor in \(V_1\), one neighbor in \(V_2\), and no neighbor in \(V_3\).
			Suppose \(x,y\in Z\) have different neighbors in \(V_1\). Let \(u\) be the only neighbor of \(x\) in \(V_1\). Since \(u\) is not adjacent to \(y\), we can recolor \(u\) with a new color and assign this color to \(y\). We may then give color \(1\) to \(x\) and color \(3\) to another vertex in \(Z\), because \(|Z|=k-2\ge3\). Assigning distinct new colors to the remaining \(k-5\) vertices of \(Z\) produces a \((k-1)\)-coloring, which is a contradiction. Hence all new vertices share the same neighbor in \(V_1\). The same reasoning works for \(V_2\).
			
			These two neighbors are adjacent because \(q=0\). Together with \(Z\), they form a \(K_k\) that shares exactly this edge with \(K_{s,s,s}\). Hence \(\{L_{k,s}\}_s\) is the unique minimizing family up to isomorphism. Theorem~\ref{th:main} gives the claimed bound and equality condition.
\end{proof}

\section*{Acknowledgements}
During the preparation of this manuscript, the authors used a large language model to refine the English writing, organize the presentation, and assist in checking mathematical reasoning. The authors independently reviewed and verified all content and take full responsibility for the work.

\end{document}